\documentclass[11pt,a4paper]{amsart}
\usepackage[T1]{fontenc}
\usepackage{lmodern,amsmath,amssymb,amsthm,booktabs,microtype}
\usepackage[margin=28mm]{geometry}
\usepackage[hidelinks]{hyperref}
\newtheorem{theorem}{Theorem}
\newtheorem{corollary}[theorem]{Corollary}
\newtheorem{lemma}[theorem]{Lemma}
\DeclareMathOperator{\tr}{tr}
\title[The McGee graph and excess two]{The McGee graph is the unique regular graph\\of girth seven and excess two}
\author{Slobodan Filipovski}
\author{Muhammad Alam}
\address[Both authors]{University of Primorska, UP FAMNIT, Koper, Slovenia}
\date{}
\makeatletter
\g@addto@macro\@setauthors{%
  \begingroup\centering\footnotesize
  Faculty of Mathematics, Natural Sciences and Information Technologies\par
  University of Primorska\par
  Koper, Slovenia\par\endgroup}
\makeatother
\begin{document}
\keywords{Moore bound, cage, excess graph, adjacency spectrum, girth seven}
\begin{abstract}
We prove that the McGee graph is the unique graph of minimum degree $d\ge 3$ and girth at least seven whose order exceeds the Moore bound by two. A bound of Garbe reduces the problem to $d\le 35$. The excess graph is a union of cycles, and each of its eigenvalues gives a cubic equation for the corresponding adjacency eigenvalues. If all these cubics were irreducible over the fields generated by the respective cycle eigenvalues, their roots would occur in triples of equal multiplicity, contradicting the trace of the adjacency matrix. An exact finite-field calculation and the first two spectral moments exclude the remaining possibilities for $d>3$.
\end{abstract}
\maketitle
\section{Introduction}

The Petersen graph gives a familiar example of the Moore bound. Starting at any vertex, one finds three neighbours and six vertices at distance two. Together with the starting vertex these account for all ten vertices. What happens if we forbid cycles of length five and six as well? In a cubic graph of girth at least seven there must then be twelve further vertices at distance three. The count gives $1+3+6+12=22$. Yet the smallest cubic graph of girth seven has 24 vertices. Our question is whether a larger degree can give the same excess of two.

This question has its origins in the cage problem. A $(d,g)$-cage is a $d$-regular graph of girth $g$ with as few vertices as possible. Tutte's 1947 study of cubic graphs \cite{tutte47} treated several of the first cases. The Petersen graph is the unique $(3,5)$-cage, and the Heawood graph, the incidence graph of the Fano plane, is the unique $(3,6)$-cage \cite{cages}. Girth seven was missing from Tutte's account. McGee supplied a cubic graph on 24 vertices in 1960 \cite{mcgee}, and Tutte later proved its uniqueness at that order \cite{tutte,survey}. Here we allow the degree to vary.

Throughout, graphs are finite, simple and undirected. Suppose that $G$ has minimum degree $d$ and girth at least seven. Starting at a vertex $v$, follow paths of at most three edges, always continuing along an edge different from the one just used. Two distinct such paths ending at the same vertex would contain a cycle of length at most six. The three distance layers around $v$ therefore contain at least $d$, $d(d-1)$ and $d(d-1)^2$ vertices, respectively. Thus
\[
 |V(G)|\ge M_d,\qquad M_d=1+d+d(d-1)+d(d-1)^2.
\]
This is the Moore bound for girth seven. We call $|V(G)|-M_d$ the \emph{excess}. In a regular graph the distance layers have exactly the indicated sizes, so the excess counts the vertices outside the ball around any chosen vertex. Alon, Hoory and Linial \cite{ahl} proved a more general form of the Moore bound using average degree.

What was known about the first few orders above this bound? Equality would give a Moore graph of diameter three. Hoffman and Singleton \cite{hs} ruled this out for $d\ge3$. The subsequent classification by Bannai and Ito and, independently, Damerell ruled out nonpolygonal Moore graphs of every diameter at least three \cite{finite,damerell}. Bannai and Ito \cite{bannai} also ruled out excess one for regular graphs of girth seven. At excess two, the McGee graph shows that the bound can be attained. We prove that it is the only example.

\begin{theorem}\label{thm}
Let $G$ have minimum degree $d\ge3$ and girth at least seven. If $|V(G)|=M_d+2$, then $d=3$ and $G$ is isomorphic to the McGee graph.
\end{theorem}

Regularity follows from a second application of the ball count. As observed in \cite{garbe}, if a vertex has degree at least $d+1$, counting from that vertex gives at least
\[
 1+(d+1)\bigl(1+(d-1)+(d-1)^2\bigr)
 =M_d+1+(d-1)+(d-1)^2
\]
vertices. Thus a graph of excess at most three is necessarily regular. Together with the exclusions at orders $M_d$ and $M_d+1$, Theorem~\ref{thm} gives the following consequence.

\begin{corollary}\label{bound}
A graph of minimum degree $d\ge4$ and girth at least seven has at least $M_d+3$ vertices. If $d$ is odd, it has at least $M_d+4$ vertices.
\end{corollary}
\begin{proof}
Only the odd-degree assertion needs a further observation. For odd $d$, the number $M_d$ is even. A graph of order $M_d+3$ would be regular of odd degree on an odd number of vertices, contrary to the handshaking lemma.
\end{proof}

\subsection*{Related work and the finite range}
One way to study small excess is to count short cycles in the original graph. Baginov\'a Jajcayov\'a, Filipovski and Jajcay \cite{countcycles} derived formulas for the numbers of cycles of lengths close to the girth in regular graphs of excess at most three. For vertex-transitive graphs, Filipovski and Jajcay \cite{transitive} used cycle counts to obtain arithmetic restrictions on the degree and girth. Here we fix the girth at seven and allow arbitrary automorphism groups.

At excess two, the two vertices outside each ball define a second graph on the same vertex set. Each component of this \emph{excess graph} is a cycle. Delorme and Pineda-Villavicencio \cite{cyclic} developed the associated matrix equation and studied the case in which the excess graph is a single cycle. Allowing several cycles matters even in the cubic case: as we show below, the excess graph of the McGee graph consists of six $4$-cycles. For bipartite graphs of excess four, Filipovski \cite{bipfour} also obtained a union of cycles and used its eigenvalues to determine which polynomials the adjacency eigenvalues must satisfy. We use the same spectral idea at girth seven, where these polynomials are cubics. For girth nine, Garbe \cite{garbe15} excluded excess two for odd minimum degree.

In 1978 Bollob\'as asked whether the difference between the minimum order and the Moore bound could be bounded by an absolute constant \cite[p.~163, Problem~11]{bollobas}. Garbe showed that already at girth seven this difference grows with the degree. More precisely, his estimate \cite[Theorem~1.1]{garbe} gives, for minimum degree $d\ge3$ and girth at least seven,
\[
 |V(G)|>M_d+\frac{(\sqrt d-2)^2}{8}.
\]
At excess two this implies $(\sqrt d-2)^2<16$, hence $d<36$. Thus the large-degree estimate leaves a concrete question about the degrees up to $35$.

At the other end of the range, two known cage results give useful comparisons. The $(4,7)$-cage has order $67$ \cite{exoo}, whereas $M_4+2=55$. De la Cruz and Piza\~na \cite{choosing} proved that a $(5,7)$-cage has order at least $110$, which already excludes $M_5+2=108$. To apply an exact-girth result here, observe that girth at least eight requires at least $2\sum_{j=0}^3(d-1)^j=M_d+(d-1)^3$ vertices, by counting from the ends of an edge. This exceeds $M_d+2$ for every $d\ge3$. The cubic case therefore follows from the uniqueness of the $(3,7)$-cage. We retain degree five in the spectral argument because its factorization illustrates the general calculation.

The proof uses the cycle components without prescribing their lengths. On an eigenspace of the excess graph, the adjacency matrix satisfies a cubic equation. If the cubic is irreducible over the field of the cycle eigenvalue, its three roots contribute equally to the adjacency spectrum. The trace shows that this cannot happen on every eigenspace. We then determine which cubics can split and use their multiplicities to finish the proof. Only this finite reducibility test requires a computer.

\section{The excess graph and the trace of $A$}

Let $G$ be $d$-regular of girth at least seven, where $d\ge3$, and put $n=|V(G)|=M_d+2$. Each component contains at least $M_d$ vertices, since it contains a ball of radius three. As $2M_d>M_d+2$, there is only one component. Join each vertex to the two vertices outside its ball. Since distance is symmetric, the resulting excess graph is $2$-regular and hence a disjoint union of cycles.

Write $A$ and $E$ for the adjacency matrices of $G$ and its excess graph, respectively, and $J$ for the all-ones matrix. The matrices counting nonbacktracking walks of lengths zero through three are
\[
 I,\qquad A,\qquad A^2-dI,\qquad A^3-(2d-1)A.
\]
For the last expression, fix adjacent vertices $u,v$. A three-step walk from $u$ to $v$ with an immediate reversal can reverse its first edge or its last edge. There are $d$ choices in either case, and the walk $u,v,u,v$ occurs in both counts. Summing the four matrices counts each pair at distance at most three once. This gives the excess-matrix identity \cite{cyclic,garbe}
\begin{equation}\label{identity}
 Q_d(A)=J-E,\qquad Q_d(x)=x^3+x^2-2(d-1)x+1-d.
\end{equation}

The principal eigenvalue $d$ of $A$ is simple, with eigenvector $\mathbf1$. If $Av=\lambda v$ and $v\perp\mathbf1$, then $Jv=0$, so \eqref{identity} gives $Ev=-Q_d(\lambda)v$. Thus every nonprincipal eigenvalue $\lambda$ determines a unique excess-graph eigenvalue $\mu$. Conversely, for a given $\mu$, the possible values of $\lambda$ are the roots of
\begin{equation}\label{cubic}
 f_\mu(x)=Q_d(x)+\mu.
\end{equation}
This distinction matters. Knowing $\mu$ gives at most three candidates for $\lambda$. To decide whether all three occur, we must look at the whole $\mu$-eigenspace. The field to use is $\mathbb Q(\mu)$, since the equations defining that eigenspace have coefficients in this field.

\begin{lemma}[Equal multiplicities]\label{triples}
Let $W_\mu=\ker(E-\mu I)\cap\mathbf1^\perp$ be nonzero. If $f_\mu$ is irreducible over $K=\mathbb Q(\mu)$, its three roots occur with equal multiplicity in the spectrum of $A$ on $W_\mu$.
\end{lemma}
\begin{proof}
The equations $Ev=\mu v$ and $\sum_i v_i=0$ have coefficients in $K$. Solving them by row reduction gives a basis of $W_\mu$ with entries in $K$. Regularity gives $AJ=JA$, and \eqref{identity} then gives $AE=EA$. Hence $A$ preserves $W_\mu$, and its restriction has characteristic polynomial in $K[x]$. On this space \eqref{identity} reads $f_\mu(A)=0$. Every eigenvalue of the restriction is therefore a root of $f_\mu$. If $f_\mu$ is irreducible, it is the minimal polynomial over $K$ of each such root. Consequently the characteristic polynomial is $f_\mu^k$ for some $k\ge1$. Since the roots are distinct in characteristic zero, each occurs $k$ times.
\end{proof}

\subsection*{The cubic example}
To see the distinction between the two spectra, label a Hamilton cycle of the McGee graph by the residues modulo $24$. Join each $i$ to $i+12$, $i+7$ or $i-7$ according as $i\equiv0,1$ or $2\pmod3$. This is a cubic graph of order $24$. Following paths of length at most three from $0,1,2$ leaves, respectively, the pairs
\[
 \{6,18\},\qquad \{5,17\},\qquad \{10,22\}.
\]
Translation by three preserves the construction, so every radius-three ball has $22$ distinct vertices. The girth is therefore at least seven, and the cubic cage uniqueness identifies the graph. The excess cycles through $0$ and $1$ are $(0,6,12,18)$ and $(1,5,13,17)$. Their translates give two cycles on the multiples of three and four on the other vertices.

Each $4$-cycle contributes two zero eigenvalues, so $\dim W_0=12$. Now $f_0(x)=x^3+x^2-4x-2$ has no rational root and hence is irreducible. Lemma~\ref{triples} gives each root multiplicity four. By contrast, the cycle eigenvalue $2$ has multiplicity six, of which one dimension is occupied by $\mathbf1$. Here $\dim W_2=5$ and $f_2(x)=x(x^2+x-4)$. Only the two conjugate quadratic roots are forced to have the same multiplicity. This is precisely where a contribution to the trace can differ from that of complete triples.

\subsection*{The trace obstruction}
Call one copy of each of the three roots a \emph{complete triple}. By Vi\`ete's formulas, every complete triple sums to $-1$, independently of $\mu$. If $f_\mu$ were irreducible for every $\mu$ with $W_\mu\ne0$, all $n-1$ nonprincipal eigenvalues would fall into complete triples. Their sum would be $-(n-1)/3$. On the other hand, $\tr A=0$, so their sum is $-d$. These values differ since
\begin{equation}\label{gap}
 n-1-3d=(d-1)(d^2-2)>0.
\end{equation}
Thus at least one $\mu$ occurring on $\mathbf1^\perp$ must give a reducible cubic. For example, in degree seven the proposed graph has $304$ vertices. Its $303$ nonprincipal eigenvalues must sum to $-7$, whereas $101$ complete triples would sum to $-101$.

\section{The exceptional degrees}

It remains to exclude $5\le d\le35$. A cycle of length $\ell$ has eigenvalues $\zeta+\zeta^{-1}$ for $\zeta^\ell=1$. If $\zeta$ has order $m$, then $m\mid\ell$ and $m\le n$. For example, the eigenvalue $2$ occurs once per cycle, and its multiplicity on $\mathbf1^\perp$ is the number of cycles minus one. Testing every $m\le n$ may thus include eigenspaces of dimension zero, but covers every possible cycle decomposition. For a fixed $m$ the primitive roots of unity are conjugate over $\mathbb Q$, so the reducibility test gives the same answer for each choice. It therefore suffices to test one primitive root $\zeta_m$ for each $1\le m\le n$, taking $\mu=\zeta_m+\zeta_m^{-1}$.

The calculation in the appendix gives the eight pairs $(d,m)$ in Table~\ref{tab}. Each exceptional degree occurs once. In every case $\mu$ is rational and $f_\mu$ is the product of a simple linear factor $x-r$ and an irreducible quadratic. All degrees absent from the table are excluded by \eqref{gap}.

\begin{table}[h]
\centering
\caption{Reducible cubics and the required difference $t$ in multiplicities.}\label{tab}
\begin{tabular}{rrrr@{\qquad}rrrr}
\toprule
$d$&$m$&$r$&$t$&$d$&$m$&$r$&$t$\\
\midrule
5&2&$-3$&$-23/2$&12&6&$-5$&$-781/7$\\
6&3&3&17&27&2&7&$9451/11$\\
8&3&$-4$&$-434/11$&31&2&$-8$&$-28770/23$\\
10&6&4&$882/13$&35&1&8&$41582/25$\\
\bottomrule
\end{tabular}
\end{table}

Fix a row of the table. On $W_\mu$, let $a$ be the multiplicity of $r$ and $b$ the multiplicity of each quadratic root. The latter multiplicities agree because the two roots are conjugate. For instance, in degree five the exceptional polynomial is
\[
 Q_5(x)-2=(x+3)(x^2-2x-2).
\]
Here $1+\sqrt3$ and $1-\sqrt3$ occur equally often, while the multiplicity of $-3$ is free to differ. The trace determines exactly how large this difference must be.

To see how the trace determines $a-b$, write $N=n-1$ and let $k$ count the complete triples on all the other eigenspaces. Counting eigenvalues, with multiplicity, gives
\[
       N=3k+a+2b.
\]
Now add the same eigenvalues. Each complete triple sums to $-1$, and the two quadratic roots sum to $-1-r$. Since the principal eigenvalue is $d$ and $\tr A=0$, we obtain
\[
       -d=-k+ar+b(-1-r).
\]
Multiplying the second equality by three and adding the first eliminates $k$:
\[
       N-3d=(3r+1)(a-b).
\]
Thus the last column of each half of Table~\ref{tab} must be an integer. Seven entries fail this test. Only degree six requires a second piece of information about the graph.

To evaluate $\tr A^2$, count closed walks of length two. Such a walk of length two goes to a neighbour and returns, giving $d$ choices at each vertex and $nd$ walks in all. In degree six, $n=189$ and $a-b=17$. After forming $b$ complete triples on the exceptional space, exactly $17$ copies of $r=3$ remain. The full nonprincipal spectrum therefore consists of these $17$ eigenvalues and $(188-17)/3=57$ triples. By \eqref{cubic} the sum of the pairwise products in a triple is $-2(d-1)$, so its roots have sum of squares $(-1)^2+4(d-1)=4d-3$. It follows that
\[
 \tr A^2=6^2+57\cdot21+17\cdot3^2=1386.
\]
The walk count instead gives $189\cdot6=1134$. This contradiction completes the proof of Theorem~\ref{thm}.

\appendix
\section{Verification of the reducible cubics}

For each $5\le d\le35$ the program \texttt{verify.cpp} tests the orders $1\le m\le M_d+2$. All calculations use integer or finite-field arithmetic.

\smallskip\noindent\emph{Rational values of $\mu$.}
The rational possibilities for $\mu$ are $2,-2,-1,0,1$, arising from orders $m=1,2,3,4,6$, respectively. Indeed, $\mu$ is an algebraic integer in $[-2,2]$, so a rational value must be one of these five integers. The equation $\zeta^2-\mu\zeta+1=0$ gives the corresponding orders. A monic cubic in $\mathbb Z[x]$ is reducible over $\mathbb Q$ precisely when it has an integer root. The candidates can also be found by hand. If $r$ is an integer root, then
\[
 (2r+1)(d-1)=r^3+r^2+\mu.
\]
Multiply by eight and reduce modulo $2r+1$. Since $2r\equiv-1$, we obtain
\[
 2r+1\mid 8\mu+1.
\]
For $m=4$, this says $2r+1\mid1$, so $r=0$ or $r=-1$. Both give $d=1$ and hence no exception. For $m=1,2,3,6$ the right-hand sides are $17,-15,-7,9$, respectively. For each signed divisor $h$ take $r=(h-1)/2$ and recover $d=1+(r^3+r^2+\mu)/h$. Keeping the integral degrees between $5$ and $35$ gives the eight roots in Table~\ref{tab}. The program checks the same list directly by Cauchy's bound, testing $|r|\le2d$ for each of the $124$ cases with $m=1,2,3,6$. It includes the $31$ cases with $m=4$ in the modular check described below. Each is the only integer root of its cubic and has nonzero derivative there, so the remaining quadratic factor is irreducible.

\smallskip\noindent\emph{The remaining orders.}
Put $K=\mathbb Q(\zeta_m+\zeta_m^{-1})$. To certify irreducibility over $K$, it suffices to find a prime $p\equiv1\pmod m$ and an element $u\in\mathbb F_p$ of exact order $m$ such that
\begin{equation}\label{modtest}
 \gcd\bigl(Q_d(x)+u+u^{-1},\,x^p-x\bigr)=1
 \qquad\text{in }\mathbb F_p[x].
\end{equation}
Indeed, if $f_\mu$ were reducible over $K$, it would have a root $\alpha\in K$. The polynomial is monic with algebraic integer coefficients, so $\alpha$ is an algebraic integer in $\mathbb Q(\zeta_m)$ and hence belongs to $\mathbb Z[\zeta_m]$. Since $u$ has exact order $m$ and $p\nmid m$, it satisfies the $m$th cyclotomic polynomial modulo $p$. The substitution $\zeta_m\mapsto u$ therefore defines a homomorphism $\mathbb Z[\zeta_m]\to\mathbb F_p$. Under this map $\alpha$ would give a root of $Q_d(x)+u+u^{-1}$ in $\mathbb F_p$, contradicting \eqref{modtest}.

For an example that can be checked by hand, take $d=7$ and $m=5$. The element $u=5$ has order five in $\mathbb F_{11}$, and $u^{-1}=9$, so $u+u^{-1}=3$ in this field. The reduced polynomial is $x^3+x^2-x-3$. One can test all eleven residues by hand. Equivalently, writing $f=x^3+x^2-x-3$, the Euclidean algorithm over $\mathbb F_{11}$ gives successive remainders
\[
 (x^{11}-x)\bmod f=-2x^2+3x+3,\qquad -4x-2,\qquad 1.
\]
Thus $f$ has no common root with $x^{11}-x$, whose roots are all the elements of $\mathbb F_{11}$. This single calculation certifies irreducibility over $\mathbb Q(\zeta_5+\zeta_5^{-1})$.

For each pair the program searches primes $p\le5\,000\,000$ congruent to $1$ modulo $m$. It checks the order of its chosen element using the prime divisors of $m$, and tests primitive powers until it finds a witness to \eqref{modtest}. The gcd is computed by first reducing $x^p$ modulo the cubic by repeated squaring. A witness is found for each of the $382\,509$ pairs in this part of the calculation. Together with the $124$ integer-root tests this accounts for all $\sum_{d=5}^{35}(M_d+2)=382\,633$ pairs. A missing witness would leave a pair unresolved. The accompanying program terminates with an error in that event. To reproduce Table~\ref{tab} and the count, run
\begin{verbatim}
g++ -std=c++17 -O2 verify.cpp -o verify
./verify
\end{verbatim}

\end{document}